\documentclass[preprint,11pt]{elsarticle}
\usepackage{amsfonts}
\usepackage[T1]{fontenc}
\usepackage{booktabs}
\usepackage{}
\usepackage{amsmath,amssymb,amsthm}
\usepackage{graphicx}
\usepackage{color}
\usepackage{soul} 
\usepackage{color, xcolor} 
\usepackage[
  colorlinks=true,
  linkcolor=blue,
  citecolor=green,
  urlcolor=red
]{hyperref}
\usepackage[all]{xy}
\makeatletter
\def\ps@pprintTitle{%
  \let\@oddhead\@empty
  \let\@evenhead\@empty
  \def\@oddfoot{\reset@font\hfil\thepage\hfil}
  \let\@evenfoot\@oddfoot}
\makeatother

\newcommand{\R}{\mathbb{R}}

\newcommand{\N}{\mathbb{N}}

\newcommand{\OR}{\mathcal O_{\R}}
\newcommand{\OG}{\mathcal O_G}
\newcommand{\NGen}{\mathcal N_G}

\newcommand{\cl}{\operatorname{cl}}
\newcommand{\Int}{\operatorname{Int}}

\newcommand{\Cp}{C_p}

\newcommand{\ct}[1]{[#1]^{\leq\omega}}

\newtheorem{defin}{Definition}[section]
\newenvironment{definition}{\begin{defin}\rm}{\end{defin}}
\newtheorem{theorem}[defin]{Theorem}
\newtheorem{lemma}[defin]{Lemma}
\newtheorem{proposition}[defin]{Proposition}
\newtheorem{corollary}[defin]{Corollary}
\newtheorem{qu}{Question}
\newtheorem{example}[defin]{Example}

\newtheorem{remark}[]{Remark}

\begin{document}

\begin{frontmatter}

\title{Open \(\mathbb R\)-factorizability and open generation of
\(\Cp(X)\) \corref{cor2}}

\author{Li-Hong Xie}
\ead{yunli198282@126.com}


\cortext[cor2]{The project is supported by the Natural Science Foundation of Guangdong Province under Grant (No. 2021A1515010381) and the Innovation Project of Department of Education of Guangdong Province (No. 2022KTSCX145).}
\address{School of Mathematics and Computational Science, Wuyi University, Jiangmen, Guangdong, 529000, P.R. China}

\begin{abstract}
We characterize open \(\R\)-factorizability and open generation of the additive
function group \(\Cp(X)\) over a Tychonoff space \(X\). The first property is
equivalent to countability of the closure of every countable subset of \(X\);
the second is equivalent to the existence of a club of countable closed
subsets of \(X\). For a Hausdorff compact space
\(K\), the criteria have concrete interpretations: \(\Cp(K)\) is openly
\(\R\)-factorizable precisely when \(K\) is scattered and \(\omega\)-monolithic,
whereas \(\Cp(K)\) is openly generated precisely when \(K\) is scattered Corson,
or equivalently strong Eberlein. The latter identification uses classical
theorems of Gruenhage and Alster. We also give explicit examples separating open \(\R\)-factorizability, open generation, and near-open generation. 
\end{abstract}


\end{frontmatter}

\section{Introduction}
The theory of \(\R\)-factorizable topological groups studies the extent to which
continuous real-valued functions on a possibly large group are controlled by
second-countable homomorphic images. A topological group \(G\) is
\emph{\(\R\)-factorizable} if every continuous \(f:G\to\R\) admits a representation
\(f=h\circ p\), where \(p:G\to H\) is a continuous surjective homomorphism onto a
second-countable topological group and \(h:H\to\R\) is continuous. Tkachenko
introduced this notion and established its basic properties in
\cite{Tk1991a, Tk1991b}; a systematic treatment is available in
\cite[Chapter~8]{AT}. Lindel\"of groups and precompact groups are among its
basic examples.

The requirement that the factorizing homomorphism be open leads to a more
restrictive class. Openly \(\R\)-factorizable groups were explicitly defined by
Zhang, Peng, and He in \cite[Definition~5.6]{ZPH}. Their work also establishes
permanence under passage from a dense subgroup to its ambient group
\cite[Corollary~5.9]{ZPH}. Related factorization questions for spaces and
topological semigroups were studied by Banakh and Dimitrova~\cite{BanakhDimitrova2010}.
For groups, openness is equivalent to being a quotient homomorphism. However,
if \(p:G\to H\) is a continuous surjective homomorphism with second-countable
range, the quotient topology on \(G/\ker p\) can be strictly finer than the
topology transported from \(H\), and need not be second-countable. The quotient
argument in \cite[Proposition~4.1]{Tk2026} explains why open factorization of
real-valued functions is equivalent to open factorization of maps into regular
second-countable spaces. We record that argument in a form suited to function
groups.

A second approach to factorization is provided by inverse spectra. Valov and
Kozlov~\cite{VK} introduced near-openly generated groups as almost limits of
factorizing almost continuous \(\sigma\)-spectra with second-countable factors
and nearly open bonding homomorphisms. They proved, in particular, that every
function group \(\Cp(X)\) is near-openly generated
\cite[Example~2]{VK}. They also considered \(\sigma\)-lattices of open
homomorphisms and exhibited several important classes admitting such lattices
\cite[Examples~1 and~3--7]{VK}. In this paper we use
\emph{openly generated group} for the open-bonding-map version of their spectral
definition. The precise convention is given in Definition~\ref{D1}.
This spectral requirement is stronger than the existence of an open
factorization separately for each continuous real-valued function.

The main purpose of this paper is to characterize the factorizations of function group \(\Cp(X)\).
 Our main results describe this difference entirely in terms of the underlying
space \(X\). First, Theorem~\ref{thm:cp} gives that \(\Cp(X)\) is openly \(\R\)-factorizable if only
if the closure \(\overline{A}\) is countable for each countable subset \(A\) in \(X\).
Second, Theorem~\ref{thm:club} proves that \(\Cp(X)\) is openly generated exactly
when \([X]^{\leq\omega}\) contains a cofinal family of closed sets which is closed
under increasing countable unions. Also, we characterize the factorizations of function group \(\Cp(X)\) when the underlying
space \(X\) is compact. We prove that,
for a Hausdorff compact space \(X\), \(\Cp(X)\) is openly \(\R\)-factorizable if and only if \(X\) is scattered and \(\omega\)-monolithic (see Theorem \ref{thm:compact-or}),
and \(\Cp(X)\) is openly generated if and only if \(X\) is scattered and  monotonically \(\omega\)-monolithic (see Theorem \ref{thm:compact-og}).

The paper organize as follows. Section~\ref{sec2} mainly study the open \(\R\)-factorization of the function group \(\Cp(X)\).
We also place these classes within the theory of \(m\)-factorizable groups.
Reznichenko and Sipacheva proved that an \(\R\)-factorizable group which is not
pseudo-\(\aleph_1\)-compact has countable pseudocharacter
\cite[Theorem~A(5)]{RS}. Combined with the quotient criterion, this implies
that every openly \(\R\)-factorizable group is \(m\)-factorizable. In Section~\ref{sec3}, we mainly give a characterization of the openly generated function group \(\Cp(X)\).
In Section~\ref{sec4}, the examples make the distinctions explicit. The groups \(\Cp([0,\omega_1))\)
and \(\Cp([0,\omega_1])\) are both openly \(\R\)-factorizable and near-openly
generated, but are not openly generated. The group \(\Cp([0,1])\) is near-openly
generated and has a countable network, yet it is not openly \(\R\)-factorizable.
In the other direction, an explicit Lindel\"of Boolean \(P\)-group of uncountable
cellularity is openly \(\R\)-factorizable but not near-openly generated. The
last example uses established factorization results for \(P\)-groups
\cite{HT}; its role here is to complete the comparison of the classes.

Throughout, all spaces are Tychonoff and all topological groups are Hausdorff.
The identity is denoted by \(e\) (or by \(0\) in additive groups).
For a closed subgroup \(P\leq G\), not necessarily normal, \(G/P\) denotes the
space of left cosets with its quotient topology. The canonical projection is
open, and this coset space is Tychonoff. We write
\([X]^{\leq\omega}=\{A\subseteq X:|A|\leq\aleph_0\}\).
A space is \emph{pseudo-\(\aleph_1\)-compact} if every locally finite family of
nonempty open sets is countable. A group is \emph{\(m\)-factorizable} if every
continuous map to an arbitrary metrizable space factors through a continuous
surjective homomorphism onto a second-countable group.
\section{A characterization of openly \(\R\)-factorizable function group \(\Cp(X)\) }\label{sec2}
Open factorization depends on the topology of the quotient by a kernel. We first express this
dependence through closed \(G_\delta\)-subgroups.

\begin{lemma}\label{lem:zero}
Let \(G\) be an openly \(\R\)-factorizable topological group with the identity \(e\), and let \(\{U_n: n\in \omega\}\) be open
neighborhoods of \(e\). There is an open continuous
surjective homomorphism \(q:G\to K\) onto a regular second-countable group
such that \(\ker q\subseteq\bigcap_{n\in \omega} U_n\).
\end{lemma}
\begin{proof}
Since \(G\) is Tychonoff, we can choose a continuous function \(u_n:G\to[0,1]\) with \(u_n(e)=0\) and
\(u_n=1\) on \(G\setminus U_n\) for each \(n\geq1\). The uniformly convergent series
\(u=\sum_{n\geq1}2^{-n}u_n\) has the required zero-set and continuous. Since \(G\) is openly \(\R\)-factorizable, There is an open continuous
surjective homomorphism \(q:G\to K\) onto a second-countable group and a continuous function \(v: K\to [0,1]\)
such that \(u=v\circ q\). Then \(q\) is our required. In fact, if \(x\in\ker q\), then \(u(x)=u(e)=0\).
\end{proof}

The next statement records the quotient argument underlying
\cite[Proposition~4.1]{Tk2026}. We include the proof and the converse
formulation used below.

\begin{theorem}\label{thm:criterion}
For a topological group \(G\), the following conditions are equivalent.
\begin{enumerate}
\item[(i)] \(G\) is openly \(\R\)-factorizable.
\item[(ii)] \(G\) is \(\R\)-factorizable and \(G/P\) is regular second-countable for
every closed \(G_\delta\)-subgroup \(P\leq G\).
\item[(iii)] \(G\) is \(\R\)-factorizable and \(G/N\) is regular second-countable for
every closed normal \(G_\delta\)-subgroup \(N\trianglelefteq G\).
\item[(iv)] \(G\) is \(\R\)-factorizable and every Hausdorff quotient group
of \(G\) with countable pseudocharacter is regular second-countable.
\end{enumerate}
\end{theorem}
\begin{proof}
Assume (i), and write \(P=\bigcap_nU_n\), where each \(U_n\) is open
and contains the closed subgroup \(P\).
Lemma~\ref{lem:zero} gives an open homomorphism \(q:G\to K\) onto a
second-countable group with \(\ker q\subseteq P\).
There is a well-defined surjection
\[
 \theta:K\to G/P,\qquad \theta(q(x))=xP.
\]
If \(p:G\to G/P\) is canonical, then \(p=\theta\circ q\).
Since \(q\) is quotient, \(\theta\) is continuous.
For open \(V\subseteq K\),
\(\theta(V)=p(q^{-1}(V))\) is open. Hence \(G/P\) is
second-countable. This proves (ii), which implies (iii).

Suppose (iii). Let \(f:G\to\R\) be a continuous function. Since \(G\) is \(\R\)-factorizable, there is a continuous surjective
homomorphism \(p:G\to H\) and \(H\) is Hausdorff and second-countable such that
\(f=h\circ p\), where \(h:H\to \R\) is continuous. The kernel \(N=\ker p\) is
closed, normal, and a \(G_\delta\)-set. Hence \(G/N\) is second-countable.
The induced continuous bijective homomorphism \(j:G/N\to H\)
satisfies \(p=j\circ q_N\), where \(q_N:G\to G/N\) is the canonical quotient homomorphism. Therefore
\(f=(h\circ j)\circ q_N\) is an open factorization.

\[
\xymatrix{
  & G \ar[dl]_{q_N} \ar[d]^p \ar[r]^f & \R \\
  G/N\ar[r]^j & H \ar[ur]_h
}
\]

Condition (i) implies (iv) by (ii): the inverse image of a
\(G_\delta\)-identity under a quotient map is a closed normal
\(G_\delta\)-subgroup. Conversely, in the preceding factorization,
the continuous injection \(j:G/N\to H\) implies
\(\psi(G/N)\leq\omega\). Thus (iv) supplies the same
second-countable quotient and implies (i).
\end{proof}

\begin{corollary}\label{cor:psi}
An openly \(\R\)-factorizable group \(G\) of countable pseudocharacter
is second-countable.
\end{corollary}
\begin{proof}
Since \(G\) is openly \(\R\)-factorizable,  apply (iii) in Theorem~\ref{thm:criterion} to \(N=\{e\}\), where \(e\) is the identity in \(G\).
\end{proof}

\begin{corollary}\cite[Proposition~4.1]{Tk2026}\label{cor:simultaneous}
 \(G\) is openly \(\R\)-factorizable if and only if every continuous map from
\(G\) to a regular second-countable space factors
through one open continuous surjective homomorphism onto a
Hausdorff and second-countable group.
\end{corollary}
\begin{proof}
Let \(f : G \to  X\) be a continuous mapping to a regular second-countable space \(X\). We can consider \(X\)
as a subspace of \(\R^\omega\). Put \(f_n=\pi_n\circ f\) for each \(n\in \omega\).

For a family \((f_n)\), choose factorizations \(f_n=h_n\circ p_n\)
onto second-countable groups. The diagonal homomorphism
\(p=(p_n)_n\), considered as a map onto its image, has a
second-countable range. We do not assert that it is open.
Its kernel \(N=\bigcap_n\ker p_n\) is a closed normal
\(G_\delta\)-subgroup. By Theorem~\ref{thm:criterion}, \(G/N\)
is second-countable. Each \(f_n\) descends continuously through
the open quotient \(q_N\).
For the last assertion, embed the target in \(\R^\N\) and apply
the first assertion to its coordinate functions. The descended
map is continuous because \(q_N\) is quotient.
\end{proof}

A group is \emph{\(m\)-factorizable} if
every continuous map from it to an arbitrary metrizable space factors
through a continuous surjective homomorphism onto a second-countable
group. We use the standard equivalence \cite[Theorem~8.5.2]{AT}
\begin{equation}\label{eq:m}
G\text{ is $m$-factorizable}
\quad\Longleftrightarrow\quad
G\text{ is $\R$-factorizable and pseudo-$\aleph_1$-compact}.
\end{equation}

\begin{corollary}\label{thm:pseudo}
Every openly \(\R\)-factorizable topological group is
pseudo-\(\aleph_1\)-compact and \(m\)-factorizable.
\end{corollary}
\begin{proof}
Suppose \(G\) is openly \(\R\)-factorizable and is not
pseudo-\(\aleph_1\)-compact. It is then a weird
\(\R\)-factorizable group. By \cite[Theorem~A(5)]{RS},
\(\psi(G)\leq\omega\). Corollary~\ref{cor:psi} makes \(G\)
second-countable, a contradiction. The \(m\)-factorizability
follows from \eqref{eq:m}.
\end{proof}

\begin{corollary}\label{cor:metric}
If \(G\) is openly \(\R\)-factorizable and \(f:G\to M\) is
continuous, where \(M\) is metrizable, then \(f\) factors
through an open continuous surjective homomorphism onto a
second-countable group.
\end{corollary}
\begin{proof}
By Corollary~\ref{thm:pseudo}, \(G\) is \(m\)-factorizable.
Hence \(f=h\circ p\) for a continuous homomorphism \(p\)
onto a Hausdorff second-countable group \(H\).
Hence, \(f(G)=h(H)\) is regular second-countable space.
Apply Corollary~\ref{cor:simultaneous} to \(f:G\to f(G)\).
\end{proof}

Next, we shall characterize the openly \(\R\)-factorizable function group \(\Cp(X)\). First, provide some definitions, terminology, and technical lemmas.

For a Tychonoff space \(X\), \(C_p(X)\) denotes the additive
group of continuous real-valued functions on \(X\), equipped
with the topology of pointwise convergence. For $A\subseteq X$, put
\[
 E_A(X)=\{f|_A:f\in C_p(X)\}\subseteq\R^A,\qquad
 N_A=\{f\in C_p(X):f|_A=0\}.
\]
The group $E_A(X)$ has the subspace topology of $\R^A$, and
$r_A:\Cp(X)\to E_A(X)$ is the restriction homomorphism defined by \( r_A(f)=f|_A\) for each \(f\in \Cp(X)\). In general
$E_A(X)$ need not equal $\Cp(A)$. These are the relative function spaces studied by
Lakhuti \cite{Lasyth}. We recall the needed restriction facts with self-contained proofs. Continuity gives
$N_A=N_{\cl_X A}$. We shall repeatedly use finite interpolation: arbitrary
real values prescribed at finitely many points of a Tychonoff space extend
to a continuous real-valued function.

A continuous map $p:Y\to Z$ is \emph{nearly open} if
$p(U)\subseteq\Int_Z\cl_Zp(U)$ for every open $U\subseteq Y$.

\begin{lemma}\label{lem:restriction}
Let \(X\) be Tychonoff and \(A\subseteq X\).
\begin{enumerate}
\item[(i)] The restriction homomorphism \(r_A:\Cp(X)\to E_A(X)\) is nearly open.
\item[(ii)] The homomorphism \(r_A:\Cp(X)\to E_A(X)\) is open if and only if \(A\) is
closed in \(X\).
\item[(iii)] If \(C=\cl_X A\), the natural algebraic identification
induces a topological isomorphism
\[
 \Cp(X)/N_A\cong E_C(X).
\]
\item[(iv)] The group \(E_A(X)\) is regular second-countable if and only if
\(A\) is countable.
\end{enumerate}
\end{lemma}

\begin{proof}
For (i), consider a basic open set
\[
 U=\{f\in \Cp(X):f(t)\in I_t\text{ for }t\in F\},
\]
where \(F\subseteq X\) is finite and the \(I_t\)'s are nonempty
open intervals. Let
\[
 V=\{v\in E_A(X):v(t)\in I_t\text{ for }t\in F\cap A\}.
\]
This is open and contains \(r_A(U)\).
To prove \(V\subseteq\cl r_A(U)\), take \(v\in V\) and a
basic neighborhood \(W\) of \(v\) in \(E_A(X)\). Then there exists a finite set \(B \subseteq A\) and nonempty open intervals \(J_t\) containing \(v(t)\) for all \(t \in B\) such that
\[
W = \{w \in E_A(X) : w(t) \in J_t \text{ for all } t \in B\}.
\]
We aim to show that \(W \cap r_A(U) \neq \emptyset\).
Consider the finite set \(K = F \cup B \subseteq X\). For each \(t\in F\setminus B\) we fix a point \(a_t\in I_t\). We define a function \(g: K \to \mathbb{R}\) by:

\[
g(t) = \begin{cases}
  v(t), & \text{if }t \in B, \\
  a_t, & \text{if } t \in F \setminus B.
\end{cases}
\]
Since \(X\) is a Tychonoff space, there exists a continuous function \(u \in C(X)\) such that \(u|_K = g\), i.e., \(u(t) = g(t)\) for all \(t \in K\). Then one can easily show that \(u \in U\) and \(r_A(u) \in W\).
Therefore, \(r_A(u) \in W \cap r_A(U)\), implying \(W \cap r_A(U) \neq \emptyset\).

For (ii), if \(A\) is closed, we claim \(r_A(U)=V\). This case was proved by Lakhuti \cite{Lasyth}. For the sake of completeness, we provide the proof. For each \(t\in F\setminus A\) we fix a point \(b_t\in I_t\).
Given \(v\in V\subseteq E_A(X)\), there is a \(g\in C_p(X)\) such that \(r_A(g)=v\). Since \(X\) is a Tychonoff space and \(A\) is closed, for each \(t\in F\setminus A\) there is a continuous function \(\varphi_t:X\to \R\)
such that \(\varphi_t(t_0)=b_t-g(t)\) whenever \(t=t_0\) and \(\varphi_t(t_0)=0\) whenever \(t_0\in (F\cup A)\setminus\{t\}\). Put
\[
f = g + \sum_{t \in F \setminus A} \varphi_t.
\]
Clearly, \(f\) is contained in \(U\) and \(r_A(f)=v\). Thus \(r_A\) is open.

Conversely, suppose \(r_A\) is open. Suppose \(A\) is not closed. Then there exists \(t \in \operatorname{cl}_X A \setminus A\).

Since \(t \in \operatorname{cl}_X A\), for any \(f \in C_p(X)\), the value \(f(t)\) is uniquely determined by its restriction \(f|_A\). Thus, \(\ker(r_A)=N_A \subseteq \ker(\operatorname{ev}_t)\), where \(\operatorname{ev}_t: C_p(X) \to \mathbb{R}\) is the evaluation map at \(t\).
Consequently, there exists a unique map \(\ell: E_A(X) \to \mathbb{R}\) such that \(\ell \circ r_A = \operatorname{ev}_t\).

\[
\xymatrix{
  & C_p(X) \ar[d]^{r_A} \ar[r]^{\text{ev}_t} & \R \\
  & E_A(X) \ar[ur]_\ell
}
\]

Since \(\operatorname{ev}_t\) is continuous on \(C_p(X)\) and \(r_A\) is a continuous open surjection, it follows that \(\ell\) is continuous on \(E_A(X)\).
Let \(V = \ell^{-1}((-1, 1))\). Then \(V\) is an open neighborhood of \(0\) in \(E_A(X)\), so there exists a finite set \(B \subseteq A\) such that the basic neighborhood
\[
W = \{v \in E_A(X) : |v(b)| < \varepsilon \text{ for all } b \in B\}
\]
is contained in \(V\) for some \(\varepsilon > 0\).

Since \(B\) is finite and \(t \notin A\) (so \(t \notin B\)), the Tychonoff property of \(X\) guarantees the existence of a continuous function \(f \in C(X)\) such that \(f(b) = 0\) for all \(b \in B\), and \(f(t) = 2\).
Let \(v = f|_A \in E_A(X)\). Since \(v(b) = f(b) = 0\) for all \(b \in B\), we have \(v \in W \subseteq V\). However, by the definition of \(\ell\), we have
\[
\ell(v) = \ell(r_A(f)) = \operatorname{ev}_t(f) = f(t) = 2 \notin (-1, 1).
\]
This contradicts the fact that \(v \in V = \ell^{-1}((-1, 1))\).
Therefore, \(A\) must be closed in \(X\).

For (iii). Since \(A\) is dense in \(C\), \(\ker(r_A)=\ker(r_C)\) holds, that is, \(N_A=N_C\). Since \(r_C\) is an
open surjection with kernel \(N_C\) by (ii), (iii) follows.

If \(A\) is countable, (iv) follows from
\(E_A(X)\subseteq\R^A\).
Conversely, suppose \(E_A(X)\) has a countable local base at
zero, refined to basic neighborhoods \(V_n\) determined by
finite sets \(B_n\subseteq A\).
If \(t\in A\setminus\bigcup_nB_n\), the neighborhood
\(V=\{v:|v(t)|<1\}\) contains none of the \(V_n\)'s. In fact, since \(X\) is Tychonoff and \(B_n\) is finite, there is a continuous function \(f_n:X\to \R\) such that
\(f_n(b)=0\) for each \(b\in B\) and \(f_n(t)=2\). Then \(f_n\in V_n\), but \(f_n\notin V\). This contradiction proves \(A=\bigcup_nB_n\).
\end{proof}

\begin{theorem}\label{thm:cp}
For a Tychonoff space \(X\), the following are equivalent.
\begin{enumerate}
\item[(i)] \(C_p(X)\) is openly \(\R\)-factorizable.
\item[(ii)] The closure in \(X\) of every countable subset is countable.
\item[(iii)] Every separable closed subspace of \(X\) is countable.
\end{enumerate}
\end{theorem}

\begin{proof}
Suppose (i), and let \(A\subseteq X\) be countable.
The subgroup \(N_A\) is closed and a \(G_\delta\)-set, since
\[
 N_A=\bigcap_{a\in A}\bigcap_{n\geq1}
       \{f\in C(X):|f(a)|<1/n\}.
\]
Theorem~\ref{thm:criterion} makes \(\Cp(X)/N_A\)
regular second-countable. Lemma~\ref{lem:restriction}(iii) identifies
this quotient \(\Cp(X)/N_A\) with \(E_{\cl_X A}(X)\), and part (iv) of that
lemma gives \(|\cl_X A|\leq\aleph_0\).

Assume (ii). We verify condition (iii) of
Theorem~\ref{thm:criterion} for the already
\(\R\)-factorizable group \(C_p(X)\).
Let \(N=\bigcap_nU_n\) be a closed \(G_\delta\)-subgroup,
where each \(U_n\) is open in \(\Cp(X)\).
Choose a basic zero neighborhood \(V_n\subseteq U_n\)
with finite coordinate set \(A_n\), and put
\(A=\bigcup_nA_n\) and \(C=\cl_X A\).
Every function vanishing on \(A\) belongs to every \(V_n\),
so \(N_C=N_A\subseteq N\).
By (ii), \(C\) is countable.
Lemma~\ref{lem:restriction}(ii) gives an open homomorphism
\(r_C:\Cp(X)\to E_C(X)\) onto a regular second-countable group. Since
the kernel \(N_C\) of \(r_C\) contained in \(N\), there is a natural map \(p: E_C(X)\to\Cp(X)/N\) such that \(q_N=p\circ r_C\), where \(q_N:C_p(X)\to C_p(X)/N\) is the natural quotient map. Since \(r_C\) and \(q_N\) are continuous, open, and surjective, so is \(p\). Thus \(\Cp(X)/N\) is regular second-countable.
as required.

\[
\xymatrix{
  & C_p(X) \ar[d]^{r_C} \ar[r]^{q_N} & C_p(X)/N \\
  & E_C(X) \ar[ur]_p
}
\]

Finally, (ii) and (iii) are equivalent because the closure
of a countable set is separable, and every separable closed
subspace is the closure in \(X\) of one of its countable
dense subsets.
\end{proof}

\begin{corollary}\label{cor:separable-X}
If \(X\) is a separable Tychonoff space, then \(C_p(X)\) is
openly \(\R\)-factorizable if and only if \(X\) is countable.
\end{corollary}

\begin{example}\label{ex:positive-cp}
If \(X\) is discrete, then \(C_p(X)=\R^X\) is openly
\(\R\)-factorizable. The same holds for
\(X=[0,\omega_1)\) with its order topology.
\end{example}

\begin{proof}
every countable subset is bounded by a countable ordinal,
so its closure is countable. Both conclusions follow from
Theorem~\ref{thm:cp}.
\end{proof}

Finally, we give the characterization of openly the \(\R\)-factorizable \(\Cp(X)\) when the underlying space \(X\) is compact.
Recall that a Hausdorff space \(X\) is \emph{\(\omega\)-monolithic} if
$\cl_X A$ has a countable network for every countable \(A\subseteq X\).
A space is \emph{scattered} if every nonempty subspace has an isolated
point.

\begin{theorem}\label{thm:compact-or}
For a compact Hausdorff space $K$, the following are equivalent:
\begin{enumerate}
\item [(i)] \(\Cp(K)\) is openly \(\R\)-factorizable;
\item [(ii)] every countable subset of \(K\) has countable closure;
\item [(iii)] \(K\) is scattered and \(\omega\)-monolithic.
\end{enumerate}
\end{theorem}
\begin{proof}
The equivalence of (i) and (ii) is Theorem~\ref{thm:cp}.
Assume (ii). Obviously, \(K\) is \(\omega\)-monolithic.

To prove scatteredness, suppose \(K\) has a nonempty closed subspace
\(P\) without isolated points. Construct nonempty relatively open sets
\(U_s\subseteq P\) for each \(s\in2^{<\omega}=\bigcup_{n\in \omega}2^n\), so that
\[
\cl_P U_{s0}\cup\cl_P U_{s1}\subseteq U_s,
\qquad \cl_P U_{s0}\cap\cl_P U_{s1}=\emptyset.
\]
Regularity and the absence of isolated points permit each step.
Choose \(x_s\in U_s\) and put \(A=\{x_s:s\in2^{<\omega}\}\).
For each branch \(b\in2^\omega\), compactness gives a point
\[
y_b\in\bigcap_m\cl_P\{x_{b|n}:n\geq m\}.
\]
This point lies in \(\cl_K A\) and in every \(\cl_P U_{b|m}\).
Distinct branches give distinct points by the disjointness condition.
Thus \(\cl_K A\) is uncountable, contradicting (ii).

Conversely, suppose that $K$ is scattered and $\omega$-monolithic.
Let $A\subseteq K$ be countable and put $L=\operatorname{cl}_K A$.
Then $L$ is compact, metrizable, and scattered.
By the Cantor--Bendixson theorem
\cite[Theorem~6.4]{Kechris1995},
there is a closed subset $P\subseteq L$ without isolated points
such that $L\setminus P$ is countable.
Scatteredness of $L$ forces $P=\emptyset$.
Consequently, $L$ is countable. Thus (ii) holds.
\end{proof}
\section{A characterization of openly generated function group \(\Cp(X)\)}\label{sec3}

An inverse system \(S=\{X_\alpha,p_\alpha^\beta,A\}\) is
an \emph{almost continuous \(\sigma\)-spectrum} if its
spaces \(X_\alpha\) are second-countable, its bonding maps \(p_\alpha^\beta\) are surjective,
\(A\) is directed and \(\sigma\)-complete(every increasing sequence in
\(A\) has a supremum in \(A\)), and whenever
\(\alpha=\sup_{n\in\omega}\alpha_n\) for an increasing sequence, the
canonical map embeds \(X_\alpha\) densely in the inverse
limit of the corresponding sequence \(\{X_{\alpha_n}, p_{\alpha_n}^{\alpha_{n+1}}, n\in \omega\}\).
If a space \(X\) is embedded in \(\varprojlim S\) in such a way that \(p_\alpha(X) = X_\alpha\) for
each \(\alpha\in A\), where \(p_\alpha : \varprojlim S\to  X_\alpha\) is the \(\alpha\)-th limit projection, then we say
that \(X\) is the {\it almost limit of spectrum} \(S\), notation \(X=\mathrm{a}\text{-}\varprojlim S\). In
case \(X\) is the almost limit of a spectrum \(S\) and for every continuous real-valued function \(f\) on \(X\) there exists \(\alpha\in A\) and a continuous function
\(f_\alpha\) on \(X_\alpha\) such that \(f = f_\alpha\circ p_\alpha\), then \(S\) is said to be a {\it factorizing
spectrum}.

\begin{definition}\label{D1}
 A topological group \(G\) is \emph{openly generated} if \(G=\mathrm{a}\text{-}\varprojlim S_G\), where \(S_G=\{G_\alpha,p_\alpha^\beta,A\}\) is a factorizing almost continuous
\(\sigma\)-spectrum consisting of regular second-countable topological groups \(G_\alpha\) and
continuous open homomorphisms \(p_\alpha^\beta\). Replacing open bonding maps
by nearly open ones gives the class of \emph{near-openly
generated groups} of Valov and Kozlov \cite{VK}.
\end{definition}

\begin{proposition}\label{prop:basic}
Every openly generated group is openly \(\R\)-factorizable and
near-openly generated. Moreover, every coordinate map of a spectrum
witnessing open generation is open.
\end{proposition}

\begin{proof}
Suppose \(G\) is openly generated group. By definition, there exists a factorizing almost continuous \(\sigma\)-spectrum
\(
S_G = \{G_\alpha, p_\alpha^\beta, A\}
\)
consisting of regular second-countable topological groups \(G_\alpha\) and continuous open homomorphisms \(p_\alpha^\beta\), such that \(G\) is the almost limit of \(S_G\), i.e., \(G = \text{a-}\varprojlim S_G\).

Fix \(\alpha\). Basic open sets in \(G\) can be written as
\(p_\beta^{-1}(V)\cap G\) with \(\beta\geq\alpha\) (if not, pass to a common upper bound), where \(V\) is open in \(X_\beta\). Surjectivity and the commutative relation of the inverse system gives
\[p_\alpha(p_\beta^{-1}(V)\cap G)=p_\alpha^\beta(p_\beta(p_\beta^{-1}(V)\cap G)=p_\alpha^\beta(V).\] Since \(p_\alpha^\beta\) is open, \(p_\alpha^\beta(V)\) is open in \(X_\alpha\).
\[
\xymatrix{
    & G \ar[dl]_{p_\alpha|_G} \ar[dr]^{p_\beta|_G} & \\
    G_\alpha & & G_\beta \ar[ll]_{p_\alpha^\beta}
}
\]
Factorization now gives open \(\R\)-factorizability, and open bonding
maps are nearly open.
\end{proof}

\begin{lemma}\label{lem:coordinates}
Every continuous homomorphism \(p:C_p(X)\to K\) into a second-countable
group factors continuously through \(r_A\) for some countable
\(A\subseteq X\). Moreover, every continuous real-valued function on $\Cp(X)$ factors
continuously through such a restriction.
\end{lemma}

\begin{proof}
Choose a countable neighborhood base \((V_n)\) at the identity of \(K\).
For each \(n\), choose a basic zero neighborhood \(W_n\subseteq
p^{-1}(V_n)\), with finite support \(F_n\). Put \(A=\bigcup_nF_n\).
Then \(N_A\subseteq\ker p\), so an induced homomorphism
\(t:E_A(X)\to K\) satisfies \(p=t\circ r_A\).
\[
\xymatrix{
  & C_p(X) \ar[d]^{r_A} \ar[r]^{p} & K \\
  & E_A(X) \ar[ur]_t
}
\]
Each \(W_n\) is the inverse image under \(r_A\) of an open neighborhood
\(W_n'\) in \(E_A(X)\). Surjectivity of \(r_A\) gives \(t(W_n')\subseteq V_n\).
Thus \(t\) is continuous at zero and hence everywhere.

For the final assertion, first use $\R$-factorizability to write a given
continuous $f:\Cp(X)\to\R$ as $f=h\circ k$, where $k$ is a continuous
homomorphism onto a second-countable group \(K'\). Applying the first part to
$k$ gives $f=(h\circ t)\circ r_B$.

\[
\xymatrix{
  E_B(X) \ar[dr]^t & C_p(X) \ar[d]^{k} \ar[r]^{f} \ar[l]_{r_B} & \R \\
  & K' \ar[ur]_h
}
\]
\end{proof}

Under the countable-closure condition of Theorem \ref{thm:cp}, each continuous real-valued function
has an open factorization. Open generation asks whether such factorizations can be chosen
coherently at increasing countable limits. This is where the club condition enters.

\begin{definition}
A family $\mathcal C\subseteq[X]^{\leq\omega}$ is a \emph{club} if it is
cofinal under inclusion and contains the union of each increasing sequence
of its members.
\end{definition}

\begin{theorem}\label{thm:club}
For a Tychonoff space \(X\), the topological group \(C_p(X)\) is openly generated if and only if there is a club \(\mathcal C\subseteq[X]^{\leq\omega}\) every member of
which is closed in \(X\).
\end{theorem}

\begin{proof}
\emph{Sufficiency.} Suppose \(\mathcal C\) is such a club. Index a
spectrum by \(\mathcal C\), ordered by inclusion, and use the groups
\(E_B(X)\) and the restriction homomorphisms
\[
 r_B^C:E_C(X)\to E_B(X)\qquad(B\subseteq C)
\]
defined by \(r_B^C(f)=f|_B\) for each \(f\in E_C(X) \). They are surjective. By Lemma~\ref{lem:restriction}, both \(r_B\) and
\(r_C\) are open, and for open \(U\subseteq E_C(X)\),
\[
 r_B^C(U)=r_B(r_C^{-1}(U))
\]
is open. Each \(E_C(X)\) is regular second-countable for each \(C\in \mathcal C\). Cofinality makes
\(\mathcal C\) directed, and its closure under increasing countable
unions makes it \(\sigma\)-complete.

The canonical map
\[F:E_B(X)\to\varprojlim_{n} E_{B_n}(X)\] is defined by \(F(f)=(r_{B_n}^B(f))_{n \geq 1}\) for each \(f\in E_B(X)\).

Since \(B=\bigcup_nB_n\), \(B_n\subseteq B_{n+1}\) and each \(r_{B{_n}}^B\) is continuous for each \(n\geq 1\), one can easily show that \(F\) is injective and continuous.

Let \(W \subseteq E_B(X)\) be a basic open set with a finite support\(\{x_1, \dots, x_k \}\subseteq B\). Since \(B = \bigcup_{n \in \omega} B_n\) and the sequence is increasing, there exists some \(N \in \omega\) such that \(x_1, \dots, x_k \in B_N\). Hence, one can find a basic open set \(W_N\) in \(E_{B_N}(X)\) with the finite support\(\{x_1, \dots, x_k \}\) such that \(W=(r_{B{_N}}^B)^{-1}(W_N)\). Let \(\pi_{B_N}: \varprojlim_{n} E_{B_n}(X) \to E_{B_N}(X)\) is the \(B_N\)-th limit projection.

\[
\xymatrix{
     E_{B}(X) \ar@{^(->}[r]^{F} \ar[dr]_{r_{B_N}^B} & \varprojlim_{n} E_{B_n}(X) \ar[d]^{\pi_{B_N}} \\
    & E_{B_N}(X)
}
\]
Define \(V = \pi_{B_N}^{-1}(W_N)\). Since \(\pi_{B_N}\) is continuous and \(W_N\) is open, \(V\) is open in the inverse limit \(\varprojlim_{n} E_{B_n}(X)\).
We claim that \[F(W) = F(E_B(X)) \cap V.\] Indeed, for any \(f \in E_B(X)\),

\[
    F(f) \in V \iff \pi_{B_N}(F(f)) \in W_N\iff r_{B_N}^B(f) \in W_N\iff f \in W.
\]
Thus, \(F\) maps basic open sets to open sets in the image. Therefore, \(F\) is a topological embedding.

 Finally, we shall prove that \(F(E_{B}(X))\) is dense in \(\varprojlim_{n} E_{B_n}(X)\). Take a non-empty basic open set \(V\) in \(\varprojlim_{n} E_{B_n}(X)\). Then one can find an open set \(W_N\) in \(E_{B_N}(X)\) such that
 \[
V = \pi_{B_N}^{-1}(W_N).
\]
Since the restriction map \(r_{B_N}^B: E_B(X) \to E_{B_N}(X)\) is surjective, there exists a continuous function \(f \in E_B(X)\) such that
\(
r_{B_N}^B(f) \in W_N.
\)
Since \(r_{B_N}^B=\pi_{B_N}\circ F\), we have \(\pi_{B_N}(F(f))\in W_N\), which implies that \(F(f)\in \pi_{B_N}^{-1}(W_N)=V \). Thus, \(F(E_B(X)) \cap V \neq \emptyset\).
 Thus the inverse system \(S=\{E_B(X), r_{B}^C, \mathcal C\}\) is a almost continuous \(\sigma\)-spectrum.

Now, we shall prove that \(C_p(X)=\mathrm{a}\text{-}\varprojlim S\). The canonical map
\[G:C_p(X)\to\varprojlim S\] is defined by \(G(f)=(r_{C}(f))_{C\in \mathcal C}\) for each \(f\in C_p(X)\), where \(r_{C}(f)=f|_C\).

\[
\xymatrix{
    C_p(X) \ar@{^(->}[r]^{G} \ar[dr]_{r_C} & \varprojlim S \ar[d]^{\pi_C} \\
    & E_C(X)
}
\]

Since \(\mathcal C\) is cofinal under inclusion, using the method previously used to prove that
\(F\) is an embedding, it is easy to obtain that \(G\) is also an embedding (Indeed, \(G\) is injective because every \(x \in X\) is contained in some \(C \in \mathcal C\); continuity follows from \(\pi_C \circ G = r_C\); and the open map property onto its image follows from the finite support argument and cofinality.). Since \(E_C(X)=\{f|_C:f\in C_p(X)\}\) for each \(C\in \mathcal C\), one can easily show that
\(\pi_C(G(C_p(X)))=E_C(X)\) holds for each \(C\in \mathcal C\). Thus, \(C_p(X)\) is \(S\)'s almost limit. Finally, by Lemma \ref{lem:coordinates}, every
continuous real-valued function \(f\) on \(C_p(X)\) factors through some
countable restriction \(r_A\), that is, there is a continuous function \(h:E_A(X)\to \R\) such that \(f=h\circ r_A\), and cofinality supplies \(B\in\mathcal C\)
with \(A\subseteq B\). The function \(f\circ G^{-1}\) therefore factors through \(\pi_B|_{G( C_p(X))}\), i.e. \(f\circ G^{-1}=(h\circ r^B_A)\circ \pi_B|_{G( C_p(X))}\).
This proves open generation.

\[
\xymatrix{
    \R &  C_p(X) \ar[l]_f \ar@{^(->}[r]^{G} \ar[d]^{r_A} &  \varprojlim S \ar[dl]^{\pi_A} \ar[d]^{\pi_B} \\
    & E_A(X) \ar[ul]^h & E_B(X) \ar[l]^{r_A^B}
}
\]

\emph{Necessity.} Suppose the topological group \(C_p(X)\) is openly generated. Then \(C_p(X)=\mathrm{a}\text{-}\varprojlim K\), where \(K=\{K_\alpha,p_\alpha^\beta,\Lambda\}\) is
a factorizing almost continuous \(\sigma\)-spectrum consisting of regular second-countable topological groups \(K_\alpha\) and
continuous open homomorphisms \(p_\alpha^\beta\).

Let \(F:C_p(X)\hookrightarrow \varprojlim K\) be  a topological group embedding such that \(p_\alpha(F(C_p(X)))=K_\alpha\) for each \(\alpha \in \Lambda\), where  \(p_\alpha : \varprojlim K\to  K_\alpha\) is the \(\alpha\)-th limit projection.
\(p_\alpha|_{F(C_p(X))}\) is open by Proposition~\ref{prop:basic} for each \(\alpha \in \Lambda\).

We construct explicitly
a countable closure operation on the coordinate set \(X\).

For each \(\alpha\in\Lambda\), since \(K_\alpha\) is regular second-countable and \(p_\alpha\circ F:C_p(X)\to K_\alpha \) is a continuous homomorphism, we can choose a countable set \(S_\alpha\subseteq X\)
and a continuous homomorphism \(t_\alpha:E_{S_\alpha}(X)\to K_\alpha\)
such that
\(
 p_\alpha\circ F=t_\alpha\circ r_{S_\alpha}
\)
 by Lemma~\ref{lem:coordinates}.

\begin{equation}
\xymatrix{
    C_p(X) \ar@{^(->}[r]^{F} \ar[d]_{r_{S_\alpha}} \ar[dr]_{p_\alpha\circ F} & \varprojlim K \ar[d]^{p_\alpha} \\
    E_{S_\alpha}(X) \ar[r]_{t_\alpha} &K_\alpha
}
\label{fac1}
\end{equation}

 For each \(x \in X\), let \(\operatorname{ev}_x^X: C_p(X) \to \mathbb{R}\) denote the evaluation map defined by \(\operatorname{ev}_x^X(f) = f(x)\). Because \(C_p(X)\) is equipped with the topology of pointwise convergence, \(\operatorname{ev}_x^X\) is a continuous real-valued function on \(C_p(X)\). Since the spectrum \(\{K_\alpha, p_\alpha^\beta, \Lambda\}\) is a factorizing spectrum, we obtain an index \(a(x) \in \Lambda\) and a continuous map \(h_x: K_{a(x)} \to \mathbb{R}\) such that
\(
    \operatorname{ev}_x^X = h_x \circ p_{a(x)}\circ F.
\)
\[
\xymatrix{
    C_p(X) \ar@{^(->}[r]^{F} \ar[d]_{ev_x^X}  & \varprojlim K \ar[d]^{p_{\alpha(x)}} \\
    \R  &K_{\alpha(x)}\ar[l]_{h_x}
}
\]

 Fix an index \(\alpha_*\in\Lambda \). For a countable \(A\subseteq X\), we first construct \(D(A)\) by induction. Define
\[
    D_0 = \{\alpha_*\} \cup \{a(x) : x \in A\}.
\]
Suppose \(D_n\) has been defined for some \(n \in \omega\). Define
\[
    D_{n+1} = D_n \cup \{b(\alpha, \beta) : \alpha, \beta \in D_n\} \cup \{a(x) : \alpha \in D_n, \ x \in S_\alpha\},
\]
where \(b(\alpha,\beta)\in\Lambda\) is a choice of a common upper bound of \(\alpha\) and \(\beta\).
Finally, the operator \(D\) is defined by

\begin{equation}
    D(A) = \bigcup_{n \in \omega} D_n.
  \label{D}
\end{equation}

Clearly, \(D(A)\) contains \(D_0\). Since \(D_n\subseteq D_{n+1}\) for each \(n\in \omega\) and \(b(\alpha, \beta)\in D_{n+1} \) for each \(\alpha, \beta \in D_n\), one can easily show that

\begin{equation}
    \alpha,\beta\in D(A)\Longrightarrow b(\alpha,\beta)\in D(A).
    \label{eq:upper-bound-rule}
\end{equation}

 Similarly, \(a(x)\in D_{n+1} \) holds for \(\alpha\in D_n\) and \(x\in S_\alpha\), one can obtain that

\begin{equation}
 \alpha\in D(A),\ x\in S_\alpha\Longrightarrow a(x)\in D(A).
 \label{eq1:upper-bound-rule}
\end{equation}

Thus, \(D(A)\) is countable and directed in \(\Lambda\). Also, we can easily show that \(D(A)\) is the smallest subset in \(\Lambda\) containing \(\{\alpha_*\} \cup \{a(x) : x \in A\}\) and satisfying (\ref{eq:upper-bound-rule}) and (\ref{eq1:upper-bound-rule}). Indeed, let \(D'\) be any subset of \(\Lambda\) containing \(\{\alpha_*\} \cup \{a(x) : x \in A\}\) and satisfying (\ref{eq:upper-bound-rule}) and (\ref{eq1:upper-bound-rule}). We show by induction that \(D_n \subseteq D'\) for all \(n \in \omega\).
For \(n=0\), \(D_0 \subseteq D'\) by definition.
Assume \(D_n \subseteq D'\). If \(\alpha, \beta \in D_n\), then \(\alpha, \beta \in D'\), so \(b(\alpha, \beta) \in D'\) by property (\ref{eq:upper-bound-rule}). If \(\alpha \in D_n\) and \(x \in S_\alpha\), then \(\alpha \in D'\), so \(a(x) \in D'\) by property (\ref{eq1:upper-bound-rule}). Thus \(D_{n+1} \subseteq D'\).
Therefore, \(D(A) = \bigcup_{n \in \omega} D_n \subseteq D'\), proving that \(D(A)\) is the smallest such subset.

For an increasing sequence \((A_n)_{n\in\omega}\), the defining rules also give
\begin{equation}
 D\Bigl(\bigcup_{n\in\omega} A_n\Bigr)=\bigcup_{n\in\omega}D(A_n).
 \label{Dc}
\end{equation}
Indeed, \(\bigcup_{n\in\omega}D(A_n)\subseteq D\Bigl(\bigcup_{n\in\omega} A_n\Bigr)\) is obvious, since \(D(A_i)\subseteq D\Bigl(\bigcup_{n\in\omega} A_n\Bigr)\) by \(A_i\subseteq \bigcup_{n\in\omega} A_n \) for each \(i\in \omega\). To prove \(\bigcup_{n\in\omega}D(A_n)\supseteq D\Bigl(\bigcup_{n\in\omega} A_n\Bigr)\), it suffices to show \(\bigcup_{n\in\omega}D(A_n)\) containing \(\{\alpha_*\} \cup \{a(x) : x \in \bigcup_{n\in\omega} A_n\}\) and satisfying (\ref{eq:upper-bound-rule}) and (\ref{eq1:upper-bound-rule}), because \(D\Bigl(\bigcup_{n\in\omega} A_n\Bigr)\) is the smallest subset in \(\Lambda\) satisfying these conditions. Since \((D(A_n))_{n\in\omega}\) is an increasing sequence and each element satisfies (\ref{eq:upper-bound-rule}) and (\ref{eq1:upper-bound-rule}), \(\bigcup_{n\in\omega}D(A_n)\) also satisfies (\ref{eq:upper-bound-rule}) and (\ref{eq1:upper-bound-rule}). \(\alpha_*\in \bigcup_{n\in\omega}D(A_n)\) is obvious. Take \( x \in \bigcup_{n\in\omega} A_n\). Then \(x \in  A_{n_0}\) for some \(n_0\in \omega\). Therefore, \(a(x)\in D(A_{n_0})\subseteq \bigcup_{n\in\omega}D(A_n)\) by \(D(A_{n_0})\) containing \(\{a(y) : y \in  A_{n_0}\}\). Thus, we have proved (\ref{Dc}).

The operator \(T\) is defined by
\begin{equation}
 T(A)=A\cup\bigcup_{\alpha\in D(A)}S_\alpha.
\label{T}
\end{equation}

Since \(A,D(A)\) and \(S_\alpha\) are countable, \(T(A)\) is a countable subset in \(X\). We shall prove that \(T\) is idempotent; that is,
\begin{equation}
 T(T(A')) = T(A')
 \label{Tid}
\end{equation}
for every countable subset \(A' \subseteq X\).

According to the definition (\ref{T}), to prove that \(T(T(A')) = T(A')\), it suffices to show that \(D(T(A')) = D(A')\). Since \(A' \subseteq T(A')\) by (\ref{T}), it follows immediately that \(D(A') \subseteq D(T(A'))\) by the definition (\ref{D}).

 To prove \(D(T(A')) \subseteq D(A')\), It suffices to show that \(D(A')\) containing \(\{\alpha_*\} \cup \{a(x) : x \in T(A')\}\) and satisfying (\ref{eq:upper-bound-rule}) and (\ref{eq1:upper-bound-rule}), because \(D(T(A'))\) is the \emph{smallest} subset of \(\Lambda\) containing \(\{\alpha_*\} \cup \{a(x) : x \in T(A')\}\) and satisfying (\ref{eq:upper-bound-rule}) and (\ref{eq1:upper-bound-rule}). Thus, it remains to show that
\(
    \{a(x) : x \in T(A')\} \subseteq D(A').
\)
Let \(x \in T(A')\) be arbitrary. Since \(D(A')\) contains \(\{a(y) : y \in A'\}\) by the definition (\ref{D}) of \(D\), it follows that \(a(x) \in D(A')\) when \(x \in A'\). If \(x \in S_\alpha\) for some \(\alpha \in D(A')\), then it follows that \(a(x) \in D(A')\) by \(D(A')\) satisfying (\ref{eq1:upper-bound-rule}). In both cases, \(a(x) \in D(A')\). Therefore, \(\{a(x) : x \in T(A')\} \subseteq D(A')\).

Thus, we have proved that \(D(T(A')) = D(A')\),  so \(T\) is idempotent (\ref{Tid}).

For an increasing sequence \((A_n)\) the defining rules also give
\begin{equation}
T\Bigl(\bigcup_{n \in \omega} A_n\Bigr)=\bigcup_{n \in \omega} T(A_n)
  \label{Tc}
\end{equation}
Indeed, since \(A_i \subseteq \bigcup_n A_n\) for every \(i \in \omega\), it follows immediately from the definition of \(T\) that \(T(A_i) \subseteq T\Bigl(\bigcup_{n \in \omega} A_n\Bigr)\). Thus, we obtain
\(
    \bigcup_{n \in \omega} T(A_n) \subseteq T\Bigl(\bigcup_{n \in \omega} A_n\Bigr).
\)

By the definition \((\ref{T})\) of \(T\), we obtain \(A_n\subseteq T(A_n)\) for each \(n\in \omega\). Thus, \(\bigcup_{n \in \omega} A_n\subseteq \bigcup_{n \in \omega} T(A_n)\). Therefore, to show that
\(T\Bigl(\bigcup_{n \in \omega} A_n\Bigr) \subseteq \bigcup_{n \in \omega} T(A_n)\), it suffices to show that \(D\Bigl(\bigcup_{n \in \omega} A_n\Bigr) \subseteq \bigcup_{n \in \omega} D(A_n)\). This follows by (\ref{Dc}). Thus, we have proved (\ref{Tc}): \(T\Bigl(\bigcup_{n \in \omega} A_n\Bigr)=\bigcup_{n \in \omega} T(A_n)\).

Set
\[
 \mathcal C=\{B\in\ct X:T(B)=B\}.
\]
\(\mathcal C\) is a club, since \(A\subseteq T(A)=T(T(A))\) for any countable set \(A\subseteq X\) witnesses cofinality and (\ref{Tc})
gives closure under increasing unions.

It remains to prove that every \(B\in\mathcal C\) is closed in \(X\). Since \(D(B)\) is a countable directed set, we can choose an increasing cofinal sequence \((\alpha_n)_{n \in \omega}\) in \(D(B)\). Put \(\alpha = \sup_{n \in \omega} \alpha_n\) in \(\Lambda\). (This supremum exists because \(\Lambda\) is \(\sigma\)-complete.)

For each \(\alpha_n\)-th limit projection \(p_{\alpha_n}:\varprojlim K \to K_{\alpha_n}\), by (\ref{fac1}) there is countable subset \(S_{\alpha_n}\) in \(X\) and a continuous homomorphism \(t_{\alpha_n}:E_{S_{\alpha_n}}(X)\to K_{\alpha_n}\) such that \(p_{\alpha_n} \circ F= t_{\alpha_n} \circ r_{S_{\alpha_n}}\). Since \(T(B)=B\) and \(\alpha_n\in D(B)\), it follows that \(S_{\alpha_n} \subseteq B\). Hence, the restriction map \(r_{S_{\alpha_n}}\) factors as a continuous homomorphism through \(r_B\); that is, \(r_{S_{\alpha_n}}=r_{S_{\alpha_n}}^B\circ r_B\), where \(r_{S_{\alpha_n}}^B:E_B(X)\to E_{S_{\alpha_n}}(X)\) is the restriction map. Thus, the map \(p_{\alpha_n}\circ F\) factors as a continuous homomorphism through \(r_B\); that is, the continuous homomorphism \( q_{\alpha_n} = t_{\alpha_n} \circ r_{S_{\alpha_n}}^B: E_B(X) \to K_{\alpha_n}\) satisfies

\begin{equation}
    p_{\alpha_n}\circ F = q_{\alpha_n} \circ r_B.
 \label{p}
\end{equation}

\[
\xymatrix{
    & C_p(X) \ar[dl]_{r_B} \ar[d]^{r_{S_{\alpha_n}}} \ar@{^(->}[r]^{F} & \varprojlim K \ar[d]^{p_{\alpha_n}} \\
    E_B(X) \ar[r]_{r_{S_{\alpha_n}}^B} & E_{S_{\alpha_n}}(X) \ar[r]^{t_{\alpha_n}} & K_{\alpha_n}
}
\]

The family \(\{q_{\alpha_n}\}_{n \in \omega}\) is compatible with the inverse system. Indeed, for \(m \leq n\), we have
\[
    p_{\alpha_m}^{\alpha_n} \circ q_{\alpha_n} \circ r_B = p_{\alpha_m}^{\alpha_n} \circ p_{\alpha_n} \circ F = p_{\alpha_m} \circ F = q_{\alpha_m} \circ r_B.
\]
Since \(r_B\) is surjective, it follows that
\begin{equation}
p_{\alpha_m}^{\alpha_n} \circ q_{\alpha_n} = q_{\alpha_m}.
\label{jiao}
\end{equation}
 Consequently, the family \(\{q_{\alpha_n}\}\) induces a continuous homomorphism \(Q: E_B(X) \to \varprojlim_n K_{\alpha_n}\) defined by \(Q(g) = (q_{\alpha_n}(g))_{n \in \omega}\). By the almost continuity of the spectrum, \(K_\alpha\) is topologically identified with the image of the canonical map \(k_\alpha:K_\alpha\hookrightarrow \varprojlim_n K_{\alpha_n}\) defined by \(k_\alpha(k)=(p_{\alpha_n}^\alpha(k))_{n \in \omega}\). To prove that

 \begin{equation}
 Q(E_B(X))\subseteq k_\alpha(K_\alpha),
 \label{in}
\end{equation}
 take any \(g \in E_B(X)\). Since \(r_B: C_p(X) \to E_B(X)\) is surjective, there exists \(f \in C_p(X)\) such that
\(
    g = r_B(f).
\)
By the definition of \(Q\) and the factorization (\ref{p}): \(p_{\alpha_n} \circ F = q_{\alpha_n} \circ r_B\), we compute the \(n\)-th coordinate of \(Q(g)\) as follows:
\[
    q_{\alpha_n}(g) = q_{\alpha_n}(r_B(f)) = (p_{\alpha_n} \circ F)(f) = p_{\alpha_n}(F(f)).
\]
Since \(F(f) \in \varprojlim K\), let \(x = p_\alpha(F(f)) \in K_\alpha\). By the compatibility of the inverse limit, the projection \(p_{\alpha_n}(F(f))\) can be written as:
\[
    p_{\alpha_n}(F(f)) = p_{\alpha_n}^\alpha(p_\alpha(F(f))) = p_{\alpha_n}^\alpha(x).
\]
Therefore, the sequence of coordinates of \(Q(g)\) is precisely
\[
    Q(g) = (q_{\alpha_n}(g))_{n \in \omega} = (p_{\alpha_n}^\alpha(x))_{n \in \omega}.
\]
By the definition of the canonical map \(k_\alpha: K_\alpha \to \varprojlim_n K_{\alpha_n}\), we have
\[
    k_\alpha(x) = (p_{\alpha_n}^\alpha(x))_{n \in \omega}.
\]
Consequently, \(Q(g) = k_\alpha(x)\). Since \(x \in K_\alpha\), it follows that \(Q(g) \in k_\alpha(K_\alpha)\). Because \(g \in E_B(X)\) was arbitrary, we conclude that (\ref{in}):
\(
     Q(E_B(X))\subseteq k_\alpha(K_\alpha).
\)

Put \(q_{\alpha}= k_\alpha^{-1}\circ Q\). Therefore, \(Q\) naturally induces a continuous homomorphism \(q_\alpha: E_B(X) \to K_\alpha\) such that \( k_\alpha\circ q_\alpha =Q\).

\[
\xymatrix{
    & \varprojlim_n K_{\alpha_n} \\
    K_\alpha \ar@{^(->}[ur]^{k_\alpha} & E_B(X) \ar[l]^{q_\alpha} \ar[u]_{Q}
}
\]

By the universal property, to prove that \( p_\alpha \circ F = q_\alpha \circ r_B,\) it suffices to verify that both sides agree on all projections.
 By the definition of \(k_\alpha\), we have \(\pi_{n} \circ k_\alpha = p_{\alpha_n}^\alpha\), where \(\pi_{n}:\varprojlim_n K_{\alpha_n}\to K_{\alpha_n}\) is the \(\alpha_n\)-th limit projections. Hence, by the compatibility of the inverse system \(p_{\alpha_n} = p_{\alpha_n}^\alpha \circ p_\alpha\), we obtain:
\[
    \pi_n \circ k_\alpha \circ (p_\alpha \circ F)= p_{\alpha_n}^\alpha\circ p_\alpha \circ F=p_{\alpha_n} \circ F.
\]

By \(k_\alpha \circ q_\alpha = Q\) and \(\pi_n \circ Q = q_{\alpha_n}\) we have:
\[
    \pi_n \circ k_\alpha \circ (q_\alpha \circ r_B) =  \pi_n \circ Q \circ r_B=q_{\alpha_n} \circ r_B.
\]

We have previously established the key identity (\ref{p}): \(p_{\alpha_n} \circ F = q_{\alpha_n} \circ r_B\). Consequently, for every \(n \in \omega\):
\[
    \pi_n \circ k_\alpha \circ (p_\alpha \circ F) = \pi_n \circ k_\alpha \circ (q_\alpha \circ r_B).
\]
Since the family of maps \(\{\pi_n \circ k_\alpha\}\) separates points in \(K_\alpha\) (as \(k_\alpha\) is a topological embedding), we conclude that the two maps themselves must be identical. Therefore,
 \begin{equation}
    p_\alpha \circ F = q_\alpha \circ r_B.
    \label{pp}
 \end{equation}
Finally, we conclude that

\[
\xymatrix{
    C_p(X) \ar@{^(->}[r]^{F} \ar[d]_{r_B}  & \varprojlim K \ar[d]^{p_{\alpha}} \\
    E_B(X)\ar[r]_{q_\alpha}  &K_{\alpha}
}
\]

Conversely, let \(x \in B\) be arbitrary. Since \(B \in \mathcal{C}\), we have \(T(B) = B\), which implies the assignment index \(a(x)\) belongs to \(D(B)\). Because \((\alpha_n)\) is cofinal in \(D(B)\), there exists some \(n \in \omega\) such that \(a(x) \leq \alpha_n \leq \alpha\).
Recall that the evaluation map on \(C_p(X)\), denoted by \(\operatorname{ev}_x^X: C_p(X) \to \mathbb{R}\), factors continuously through \(p_{a(x)} \circ F\). Since \(a(x) \leq \alpha\), it follows that \(\operatorname{ev}_x^X\) factors continuously through \(p_\alpha \circ F\). That is, there exists a continuous homomorphism \(e_x: K_\alpha \to \mathbb{R}\) such that
\[
    \operatorname{ev}_x^X = e_x \circ p_\alpha \circ F.
\]
Let \(\operatorname{ev}_x^B: E_B(X) \to \mathbb{R}\) denote the evaluation map on \(E_B(X)\). Since \(\operatorname{ev}_x^X = \operatorname{ev}_x^B \circ r_B\), we have
\[
    \operatorname{ev}_x^B \circ r_B = e_x \circ p_\alpha \circ F.
\]

We now define a map \(\Phi: K_\alpha \to E_B(X)\) by setting
 \begin{equation}
    (\Phi(k))(x) = e_x(k) \quad \text{for all } k \in K_\alpha, \ x \in B.
  \label{hi}
 \end{equation}
To see that \(\Phi(k) \in E_B(X)\), since \(p_\alpha \circ F\) is surjective, there exists \(f \in C_p(X)\) such that \(k = p_\alpha(F(f))\). Then \((\Phi(k))(x) = e_x(p_\alpha(F(f))) = f(x)\), so \(\Phi(k) = f|_B \in E_B(X)\). The map \(\Phi\) is continuous because \(E_B(X)\) carries the initial topology induced by the evaluations \(\{\operatorname{ev}_x^B\}_{x \in B}\), and by (\ref{hi}), \(\operatorname{ev}_x^B \circ \Phi = e_x\) is continuous for every \(x \in B\). Moreover, \(\Phi\) is a homomorphism since each \(e_x\) is a homomorphism (because \(\operatorname{ev}_x^X = e_x \circ p_\alpha \circ F\), where \(\operatorname{ev}_x^X\) is a homomorphism and \(p_\alpha \circ F\) is a surjective homomorphism, forcing \(e_x\) to be a homomorphism). Finally, by construction, for every \(f \in C_p(X)\),
\[
    \Phi(p_\alpha(F(f))) = f|_B = r_B(f).
\]
That is, \( r_B = \Phi \circ p_\alpha \circ F.\)

\[
\xymatrix{
    C_p(X) \ar@{^(->}[r]^{F} \ar[d]_{r_B}  & \varprojlim K \ar[d]^{p_{\alpha}} \\
    E_B(X)  &K_{\alpha}\ar[l]_{ \Phi}
}
\]
Combining the commutative relations (\ref{pp}): \(p_\alpha \circ F = q_\alpha \circ r_B\), we obtain:
\[
    p_\alpha \circ F = q_\alpha \circ \Phi \circ p_\alpha \circ F.
\]
Since \(p_\alpha \circ F\) is surjective, this implies \(q_\alpha \circ \Phi = \operatorname{id}_{K_\alpha}\). Similarly, we get \(\Phi \circ q_\alpha = \operatorname{id}_{E_B(X)}\) by
\(
    r_B = \Phi \circ q_\alpha \circ r_B
\)
and \(r_B\) being surjective.
Therefore, \(q_\alpha\) and \(\Phi\) are mutually inverse topological isomorphisms between \(K_\alpha\) and \(E_B(X)\).
Since \(F\) is a topological group embedding and \(C_p(X)\) is the almost limit, the composition \(p_\alpha \circ F\) is an open continuous homomorphism. Because \(\Phi\) is a homeomorphism, their composition \(r_B = \Phi \circ (p_\alpha \circ F)\) is an open map.

We have shown that the restriction map \(r_B: C_p(X) \to E_B(X)\) is open. By Lemma \ref{lem:restriction}, a restriction map \(r_B\) is open if and only if \(B\) is closed in \(X\). Therefore, every \(B \in \mathcal{C}\) is closed in \(X\).
\end{proof}

For applications, it is often easier to construct a
closed enlargement of each countable set than to specify a club
directly. The following equivalent formulation makes this approach
precise.

\begin{lemma}\label{lem:hulls}
For a space \(X\), the existence of a club of countable closed subsets
is equivalent to the existence of a map
\(T:[X]^{\leq\omega}\to[X]^{\leq\omega}\) with the following properties:
\begin{enumerate}
\item [(i)] \(A\subseteq T(A)\) and \(T(A)\) is closed in \(X\);
\item [(ii)] \(A\subseteq B\) implies \(T(A)\subseteq T(B)\);
\item [(iii)] \(T(T(A))=T(A)\);
\item [(iv)] \(T(\bigcup_n A_n)=\bigcup_n T(A_n)\) for every increasing
sequence \((A_n)\) of countable sets.
\end{enumerate}
\end{lemma}
\begin{proof}
Given a club \(\mathcal C\), choose \(C_F\in\mathcal C\) for every finite
\(F\subseteq X\), recursively on \(|F|\), so that
\[
F\cup\bigcup_{E\subsetneq F}C_E\subseteq C_F.
\]
For \(F=\emptyset\), choose any member of \(\mathcal C\).
Cofinality permits every subsequent choice. In particular,
\(E\subseteq F\) implies \(C_E\subseteq C_F\).
Define
\[
H(A)=\bigcup\{C_F:F\subseteq A\text{ is finite}\}.
\]
If \(A\) is finite, \(H(A)=C_A\). If \(A\) is countably infinite, take
increasing finite sets \(F_n\) with union \(A\). Then
\(H(A)=\bigcup_n C_{F_n}\in\mathcal C\).
The map \(H\) is extensive and monotone, and it preserves increasing
countable unions because a finite subset of such a union lies in
one term. Put
\[
T(A)=\bigcup_{n\geq0}H^n(A),\qquad H^0(A)=A.
\]
The terms with \(n\geq1\) form an increasing sequence in \(\mathcal C\),
so \(T(A)\in\mathcal C\). Moreover,
\(H(T(A))=\bigcup_n H^{n+1}(A)=T(A)\), which proves idempotence of \(T\).
Monotonicity is immediate, and property (iv) follows by commuting the
two countable unions and using the same property for each \(H^n\).

Conversely, the fixed points of an operator satisfying (i)--(iv) form
a club: \(T(A)\) is a countable closed fixed point containing \(A\), and
the union of an increasing sequence of fixed points is a fixed point.
\end{proof}

\begin{corollary}\label{cor:hull-cp}
The group \(\Cp(X)\) is openly generated if and only if \(X\) admits an
operator as in Lemma~\ref{lem:hulls}.
\end{corollary}

Recall that \[
\Sigma(\R^\Gamma)=\{x\in\R^\Gamma:|\text{supp}(x)|\leq\aleph_0\},\]
where \( \text{supp}(x)=\{\gamma:x(\gamma)\neq0\}\). A compact space is \emph{Corson} if it embeds in such a \(\Sigma\)-product. 
It is \emph{strong Eberlein} if it embeds in
\[
\sigma(2^\Gamma)=\{x\in\{0,1\}^\Gamma:|\text{supp}(x)|<\aleph_0\}.
\]

To connect the club condition with Corson compactness, we use the
following terminology. An \emph{external network} for \(F\subseteq X\)
is a family \(\mathcal N\) of subsets of \(X\) such that for every
\(x\in F\) and open neighborhood \(U\) of \(x\), some \(N\in\mathcal N\)
satisfies \(x\in N\subseteq U\). A space is
\emph{monotonically \(\omega\)-monolithic} if to every countable \(A\)
one can assign a countable external network \(\mathcal N(A)\) for
\(\cl_X A\), monotonically in \(A\) and preserving increasing unions
whose union is countable; see \cite{Gruenhage}.

\begin{proposition}\label{prop:monotone}
If $X$ has a club of countable closed subsets, then $X$ is
monotonically $\omega$-monolithic. Consequently, if $X$ is compact
Hausdorff, then $X$ is Corson.
\end{proposition}

\begin{proof}
Take \(T\) from Lemma~\ref{lem:hulls} and put \(
\mathcal N(A)=\{\{x\}:x\in T(A)\}.
\)
Since \(\cl_X A\subseteq T(A)\), this is a countable external network
for \(\cl_X A\). Monotonicity and preservation of increasing countable
unions follow from the corresponding properties of \(T\).
These also imply the union condition for any increasing chain with
countable union: exhaust that union by finite sets, each contained
in a member of the chain, and use monotonicity.
For compact \(X\), apply \cite[Corollary~2.2]{Gruenhage}.
\end{proof}

The preceding proposition supplies Corson compactness
from the club condition. In the scattered case, Alster's theorem
provides the finite-support representation from which we will
construct a club in the reverse direction.

\begin{theorem}\label{thm:compact-og}
For a compact Hausdorff space \(K\), the following are equivalent:
\begin{enumerate}
\item [(i)] \(\Cp(K)\) is openly generated;
\item [(ii)] \([K]^{\leq\omega}\) contains a club of closed sets;
\item [(iii)] \(K\) is scattered and Corson;
\item [(iv)] \(K\) is strong Eberlein;
\item [(v)] \(K\) is scattered and monotonically \(\omega\)-monolithic.
\end{enumerate}
\end{theorem}
\begin{proof}
Theorem~\ref{thm:club} gives (i)\(\Leftrightarrow\)(ii).
Condition (ii) implies the countable-closure condition, and hence
scatteredness by Theorem~\ref{thm:compact-or}.
Proposition~\ref{prop:monotone} gives (v).
Gruenhage's theorem \cite[Corollary~2.2]{Gruenhage} gives
(v)\(\Rightarrow\)(iii), and Alster's theorem \cite{Alster} gives
(iii)\(\Rightarrow\)(iv).

It remains to prove (iv)\(\Rightarrow\)(ii) explicitly.
Identify \(K\) with a compact subspace of \(\sigma(2^\Gamma)\).
For countable \(A\subseteq K\), put
\[
S(A)=\bigcup_{a\in A}\text{supp}(a),
\qquad
T(A)=\{x\in K:\text{supp}(x)\subseteq S(A)\}.
\]
The set \(S(A)\) is countable. There are only countably many finite
subsets of \(S(A)\), so \(T(A)\) is countable. Also,
\[
T(A)=K\cap\bigcap_{\gamma\notin S(A)}\{x:x(\gamma)=0\}
\]
is closed. The map \(T\) is extensive and monotone. Since
\(A\subseteq T(A)\) and all supports in \(T(A)\) lie in \(S(A)\), we have
\(S(T(A))=S(A)\) and hence \(T(T(A))=T(A)\).

If \(A_n\) is increasing and \(A=\bigcup_n A_n\), then
\(S(A)=\bigcup_n S(A_n)\). Every \(x\in T(A)\) has finite support, so
its support is contained in \(S(A_n)\) for some \(n\). Thus
\[
T\Bigl(\bigcup_n A_n\Bigr)=\bigcup_n T(A_n).
\]
Lemma~\ref{lem:hulls} now gives (2).
\end{proof}

\begin{corollary}\label{cor:corson}
For a Corson compact space \(K\), the following are equivalent:
\begin{enumerate}
\item [(i)]\(\Cp(K)\) is openly \(\R\)-factorizable;
\item [(ii)] \(\Cp(K)\) is openly generated;
\item [(iii)]\(K\) is scattered.
\end{enumerate}
\end{corollary}

\begin{proof}
Every Corson compact space is \(\omega\)-monolithic. Indeed, in a
\(\Sigma\)-product representation, the closure of a countable set uses
only the countable union of its supports, and thus embeds in a
countable product of real lines. Apply
Theorems~\ref{thm:compact-or} and~\ref{thm:compact-og}.
\end{proof}

\section{Some examples}\label{sec4}
We begin with explicit clubs and an ordinal example where the countable-closure condition holds but no club exists. These examples show how the distinction between the two
characterizations appears in familiar spaces.

\begin{example}\label{ex:positive}
Let \(X\) satisfy one of the following conditions. Then \(\Cp(X)\) is openly generated.
\begin{enumerate}
\item[(i)] \(X\) is countable.
\item[(ii)] Every countable subset of \(X\) is closed.
\item[(iii)] \(X=\bigoplus_{i\in I}X_i\), with each \(X_i\) countable.
\item[(iv)] \(X=D\cup\{\infty\}\) is the one-point compactification of an
infinite discrete space \(D\).
\end{enumerate}
\end{example}

\begin{proof}
For (i), put \(\mathcal C=\{X\}\). For (ii), put \(\mathcal C=\ct X\). For (iii), put \(\mathcal C=\{\bigcup_{i\in \alpha}X_i: \alpha\in \ct I\}\). For (iv), put \(\mathcal C=\{\{\infty\}\cup A:A\in  \ct D\}\).
Then every \(\mathcal C\) is a club, every member of
which is closed in \(X\),  of \(\ct X\). Apply Theorem~\ref{thm:club}.
\end{proof}

\begin{theorem}\label{thm:ordinal}
For either $X=[0,\omega_1)$ or $X=[0,\omega_1]$ with its order topology, \( C_p(X)\) is both openly \(\R\)-factorizable and near-open generated, but not open generated.
\end{theorem}

\begin{proof}
Every countable subset of $[0,\omega_1)$ is bounded by a countable
ordinal, so its closure is countable. For $[0,\omega_1]$, a
countable subset is contained in $[0,\beta]\cup\{\omega_1\}$ for
some $\beta<\omega_1$, and this is again countable and closed.
Theorem~\ref{thm:cp} gives open $\R$-factorizability, while
near-open generation follows from \cite[ Example~2]{VK}.

Suppose $\mathcal C$ were a club of countable closed subsets of $X$.
Inductively choose $B_n\in\mathcal C$ and $\beta_n<\omega_1$ so that
\[
 B_n\subseteq B_{n+1},\qquad
 \sup(B_n\cap\omega_1)<\beta_n,\qquad
 \beta_n\in B_{n+1}.
\]
Each step is possible because $B_n\cap\omega_1$ is countable and
$\mathcal C$ is cofinal. The sequence $(\beta_n)$ is strictly
increasing. Put $\delta=\sup_n\beta_n<\omega_1$ and
$B=\bigcup_nB_n$. For every $n$, $\delta>\sup(B_n\cap\omega_1)$,
so $\delta\notin B$. But all $\beta_n$ belong to $B$ and converge
to $\delta$, giving $\delta\in\cl_XB\setminus B$. This contradicts
$B\in\mathcal C$. Apply Theorem~\ref{thm:club}.
\end{proof}

\begin{theorem}\label{thm:interval}
The group \(G=C_p([0,1])\) has the following properties.
\begin{enumerate}
\item[(i)] \(G\) is near-openly generated and \(m\)-factorizable.
\item[(ii)] \(G\) has a countable network. Furthermore, \(G\) has a countable pseudocharacter.
\item[(iii)] \(G\) is not openly \(\R\)-factorizable.
\item[(iv)] There is a nearly open continuous bijective homomorphism
from \(G\) onto a second-countable group which is not open.
\item[(v)] \(G\) is a continuous homomorphic image of a Polish group.
\end{enumerate}
\end{theorem}
\begin{proof}
Near-open generation is known for all function groups. Such groups have
countable cellularity \cite[ Example~8]{VK}, hence are
pseudo-$\aleph_1$-compact; together with $\R$-factorizability and
\eqref{eq:m}, this proves (i).

The identity map
\[
 (C([0,1]),\|\cdot\|_\infty)\longrightarrow C_p([0,1])
\]
is a continuous surjective homomorphism.
Its domain is a separable Banach space and hence a Polish group.
The images of a countable base form a countable network
for \(G\). Thus, \(G\) has a countable pseudocharacter. This proves (ii) and (v).

It is not second-countable by Lemma~\ref{lem:restriction}(iv)
with \(A=X=[0,1]\); Corollary~\ref{cor:psi} also proves (iii).

The restriction \(r_{\mathbb{Q}}:G\to E_{\mathbb{Q}}([0,1])\) is a continuous
bijective homomorphism because \(\mathbb{Q}\) is dense.
Its range is second-countable.
Lemma~\ref{lem:restriction} shows that it is nearly open
but not open, since \(\mathbb{Q}\) is not closed. This proves (iv).

\end{proof}

\begin{remark}
Thus near-open generation, \(m\)-factorizability, and countable network
weight do not imply open \(\R\)-factorizability. The latter property
is not preserved by arbitrary continuous surjective homomorphisms,
even from Polish groups. A nearly open homomorphism onto a
second-countable group need not give a second-countable quotient by
its kernel: in the preceding example, \(\ker r_D=\{0\}\).
\end{remark}

The preceding example separates near-open generation from
open \(\R\)-factorizability in one direction. For the reverse separation,
we must leave the class of function groups, since every \(\Cp(X)\) is
near-openly generated. \(P\)-groups provide a convenient setting.

\begin{proposition}\label{prop:P}
For a \(P\)-group \(G\), the following are equivalent:
open \(\R\)-factorizability, \(\R\)-factorizability,
\(m\)-factorizability, and pseudo-\(\aleph_1\)-compactness.
\end{proposition}
\begin{proof}
For $P$-groups, $\R$-factorizability and pseudo-$\aleph_1$-compactness
are equivalent by \cite[Theorem~1.1]{HT}; \eqref{eq:m} gives the
equivalence with $m$-factorizability. By Corollary \ref{thm:pseudo}, it suffices to show that \(\R\)-factorizability implies that open \(\R\)-factorizability for \(P\)-group.

Suppose \(G\) is $\R$-factorizable. Let $N=$ be a normal $G_\delta$-subgroup of \(G\) and hence open.
The discrete quotient $G/N$ is countable, since its cosets form a locally
finite family of open sets and $G$ is pseudo-$\aleph_1$-compact.
Thus, $G/N$ is regular second countable. Hence, \(G\) is openly \(\R\)-factorizable by Theorem \ref{thm:criterion}.
\end{proof}

\begin{theorem}\label{thm:boolean}
There exists a Lindel\"of Boolean \(P\)-group which is
openly \(\R\)-factorizable and has uncountable cellularity.
In particular, it is not near-openly generated.
\end{theorem}
\begin{proof}
Let \(B=[\omega_1]^{<\omega}\), with symmetric difference
as its operation and \(\emptyset\) as its identity.
For each countable \(A\subseteq\omega_1\), put
\[
 N_A=\{F\in B:F\cap A=\emptyset\}.
\]
These subgroups form an identity neighborhood base
for a Hausdorff group topology.
Indeed, two different finite subsets are distinguished
by a coordinate.
Since \(\bigcap_nN_{A_n}=N_{\bigcup_nA_n}\), \(B\)
is a \(P\)-group.

Let \(L=\omega_1\cup\{\infty\}\), where ordinal points
are isolated and neighborhoods of \(\infty\) have
countable complement.
Every finite power \(L^n\) is Lindel\"of, by induction.
An open cover has a member containing
\((\infty,\ldots,\infty)\); this member contains
\((L\setminus A)^n\) for some countable \(A\subseteq\omega_1\).
The complement of this box is a countable union of
subspaces
\[
 \{(x_1,\ldots,x_n):x_i=\alpha\},
 \qquad i\leq n,\quad\alpha\in A,
\]
each homeomorphic to \(L^{n-1}\).
The induction hypothesis gives a countable subcover
on each of them.

Define \(s:L\to B\) by \(s(\infty)=\emptyset\)
and \(s(\alpha)=\{\alpha\}\).
It is continuous: at \(\infty\), the inverse
image of \(N_A\) is \(L\setminus A\).
Finite sums of \(s\) give continuous maps \(L^n\to B\)
whose images cover all finite subsets as \(n\) varies.
Thus \(B\) is Lindel\"of.
Lindel\"of groups are \(\R\)-factorizable, so
Proposition~\ref{prop:P} makes \(B\) openly
\(\R\)-factorizable.

For every \(\alpha<\omega_1\),
\[
 V_\alpha=\{F\in B:F\cap(\alpha+1)=\{\alpha\}\}
          =\{\alpha\}+N_{\alpha+1}
\]
is nonempty and open.
These sets are pairwise disjoint: \(V_\alpha\)
consists of the finite sets with minimum \(\alpha\).
Near-openly generated groups
have countable cellularity \cite[ Example~8]{VK}, so $B$ is not
near-openly generated.
\end{proof}

Let $\OG$, $\OR$, and $\NGen$ denote the classes of openly generated, openly $\R$-factorizable, and near-openly generated groups, respectively.
The results above give
\[
 \OG\subsetneq\OR\cap\NGen,\qquad
 \OR\not\subseteq\NGen,\qquad \NGen\not\subseteq\OR.
\]
Both $\OR$ and $\NGen$ consist of $m$-factorizable groups. In particular,
open generation is strictly stronger even than the conjunction of the
other two properties.

\begin{center}
\small
\begin{tabular}{lcccc}
\toprule
Group & Openly generated & Openly $\R$-fact. & Near-openly gen. & $m$-fact.\\
\midrule
$\Cp([0,\omega_1])$ & No & Yes & Yes & Yes\\
$\Cp([0,1])$ & No & No & Yes & Yes\\
$B$ of Theorem~\ref{thm:boolean} & No & Yes & No & Yes\\
\bottomrule
\end{tabular}
\end{center}

\section*{References}


\def\cprime{$'$}

\end{document}